\documentclass[11pt,a4paper]{article}
\usepackage[T1]{fontenc}
\usepackage[utf8]{inputenc}
\usepackage{lmodern}
\usepackage{colortbl}
\usepackage{tikz}
\usepackage[margin=25mm]{geometry}
\usepackage{amsmath,amssymb,amsthm}
\usepackage{microtype}
\usepackage[hidelinks,hypertexnames=false]{hyperref}
\hypersetup{pdftitle={Lagrange Multipliers Before the Maximum}}
\newcommand{\R}{\mathbb R}
\newcommand{\Rpp}{\mathbb R^n_{++}}

\newcommand{\bx}{\boldsymbol{x}}
\newcommand{\by}{\boldsymbol{y}}
\newcommand{\bz}{\boldsymbol{z}}
\newcommand{\ba}{\boldsymbol{a}}
\newcommand{\bbf}{\boldsymbol{f}}

\newcommand{\bF}{\boldsymbol{F}}
\newcommand{\be}{\boldsymbol{e}}
\newcommand{\bone}{\boldsymbol{1}}
\newcommand{\bc}{\boldsymbol{c}}

\newcommand{\N}{\mathbb N}
\newcommand{\balpha}{\boldsymbol{\alpha}}
\newcommand{\bbeta}{\boldsymbol{\beta}}
\newtheorem{theorem}{Theorem}
\newtheorem{lemma}{Lemma}
\newtheorem{claim}{Claim}

\newtheorem{proposition}{Proposition}
\newtheorem*{miranda}{Poincar\'e--Miranda theorem}
\newtheorem*{hs}{Hartman--Stampacchia theorem}
\theoremstyle{remark}
\newtheorem{example}{Example}
\title{Lagrange Multipliers Before the Maximum}
\author{Achille Basile\thanks{ Dipartimento di Scienze Economiche e Statistiche,
Università Federico II, 80126 Napoli, Italy,
E-mail: basile@unina.it.},\,
{Anna De Simone\thanks{Dipartimento di Matematica e Applicazioni \lq\lq R. Caccioppoli\rq\rq,
Università Federico II, 80126 Napoli, Italy,
E-mail: anna.desimone@unina.it.}} ,\,
{Ciro Tarantino\thanks{ Dipartimento di Scienze Economiche e Statistiche,
Università Federico II, 80126 Napoli, Italy,
E-mail: ctarant@unina.it.}\,
}}

\begin{document}
\maketitle
\vspace{-2em}
\begin{abstract}

We study the solvability of Lagrange multiplier equations under a single linear budget constraint, without first assuming or establishing the existence of a maximum. More generally, we consider continuous strictly positive vector fields on an open box or the positive orthant. Boundary conditions controlling simultaneous approaches to the boundary guarantee a feasible point at which the field is proportional to the vector of budget coefficients. In the orthant, an explicit change of variables gives a proof using the Poincar\'e--Miranda theorem. A Hartman--Stampacchia argument then treats both domains. A refinement replaces the absolute boundary assumptions by ratio conditions invariant under positive rescaling of the field. Although the two existence principles are equivalent to Brouwer's fixed-point theorem, their applications highlight different aspects of the problem. 
\end{abstract}

\section{Introduction}
Let $D$ be an open subset of $\R^n$, with $n\ge 2$, let $\Phi\in C^1(D)$, and let $\ba=(a_1,\ldots,a_n)\in \Rpp.$
Consider the problem
\begin{equation}
\text{maximize }\Phi(\bx)
\quad\text{subject to}\quad
\bx\in D,\qquad \ba\cdot\bx=H.
\label{eq:optimization}
\end{equation}
In the usual order of reasoning, one first proves that a maximum exists
and then derives that a point of maximum necessarily satisfies the Lagrange equations
\begin{equation}
\nabla\Phi(\bx)=\lambda\ba,
\qquad \ba\cdot\bx=H.
\label{eq:lagrange}
\end{equation}
Conversely, if the feasible set is convex and $\Phi$ is concave on it,
any solution of \eqref{eq:lagrange} is a global maximizer of the
constrained problem. This raises a natural question: can we prove that the equations (\ref{eq:lagrange})
have a solution in $D$ without first assuming or establishing the existence of
a maximum?

More generally, with reference to a vector field $\bbf=(f_1,\ldots,f_n): D\to\Rpp$, we can restate the question as: under what conditions does the hyperplane section
$\{\bx\in D:\ba\cdot\bx=H\}$ contain a point at which the field is
normal to the hyperplane? We seek $\bx\in D$ and $\lambda>0$ such that
$\bbf(\bx)=\lambda\ba$ and $\ba\cdot\bx=H$. Equivalently, we seek a
solution of
\begin{equation}
\ba\cdot\bx=H,\qquad
a_i f_1(\bx)-a_1f_i(\bx)=0\quad(i=2,\ldots,n).
\tag{S}\label{eq:system}
\end{equation}

We consider two domains: the strictly positive orthant $D=\Rpp$, with
$H>0$, and the bounded open box
\[
D=\prod_{i=1}^n]\alpha_i,\beta_i[,
\]
where $\balpha=(\alpha_1,\ldots,\alpha_n)$ and
$\bbeta=(\beta_1,\ldots,\beta_n)$ belong to $\R^n$,
$\alpha_i<\beta_i$, and
\begin{equation}
\ba\cdot\balpha<H<\ba\cdot\bbeta.
\label{eq:boxbudget}
\end{equation}
The motivation for the present note
comes from the first attempt at a rigorous proof of the
existence of consumer equilibrium, due to Amoroso
\cite{Amoroso}. In this case the coefficients $a_i$  represent prices, $H$ the wealth,
and $\Phi$ the utility function of a  consumer whose equilibrium consists in consuming a bundle  of feasible goods (i.e., belonging to $\{\bx\in D:\ba\cdot\bx=H\}$)  where the utility takes the maximum value.
Recently, the article \cite{Basile} by Basile and Tonin   has brought to light gaps in Amoroso's proof that restrict the scope of \cite{Amoroso} to the case of additively separable utility functions. More important for us is the fact that \cite[Proposition 3]{Basile} shows that the system (\ref{eq:lagrange}) may have no solutions even under some analytically strong assumptions that are natural in  consumer theory. These are: $\Phi\in C^2(D)$ with negative definite Hessian matrix, with strictly positive derivatives $\Phi_{x_i}$ and such that
$\lim\limits_{s \to \alpha_i} \Phi_{x_i}(s, x_{-i}) = +\infty$,\,\,
$\lim\limits_{s \to \beta_i} \Phi_{x_i}(s, x_{-i}) = 0$, 
for every $i=1,\dots,n$ and every $x_{-i}=(x_j)_{j\neq i} \in \prod_{j\neq i}{]\alpha_j, \beta_j[}$.

The answer can be negative because limits of the partial derivatives, taken
with the other variables fixed, need not control simultaneous
boundary approaches along the budget hyperplane
$\ba\cdot\bx=H$.
 Hence, we look for sufficient conditions under which the answer is positive. 
The boundary conditions below address precisely this issue.
\par

Observe that if one takes $\balpha$ to be the origin and  every $\beta_i=+\infty$, the set $D$ expands to the strictly positive orthant $\Rpp$, and 
(\ref{eq:boxbudget}) reduces to $H>0$. In this case the  problem (\ref{eq:system})   corresponds to 
the usual setting in modern accounts of the
consumer problem; see, for example, Jehle and Reny~\cite{JR} or Osborne
and Rubinstein~\cite{OR}. The difficulties coming from the upper boundary  of $D$  disappear; nevertheless \cite[Example 2]{Basile} shows that the system (\ref{eq:lagrange}) still may have no solutions. Hence, even in the $D=\Rpp$ case the existence of solutions to (\ref{eq:system}) is worth investigating.

Our boundary assumptions control simultaneous approaches to the
boundary of $D$. They first give an existence theorem under absolute
component bounds. Theorem~\ref{prop:ratios} subsequently replaces
these bounds by strictly weaker ratio conditions, invariant under
positive rescaling of the field. The orthant case also admits an
explicit Poincar\'e--Miranda proof, whose change of variables encodes
both the hyperplane constraint and the multiplier.
\par

\section{Boundary conditions and existence theorems}

We use the following notation
\[
{\cal H}_D=\{\bx\in D:\ba\cdot\bx=H\},\qquad
{\cal H}_{\overline D}=\{\bx\in\overline D:\ba\cdot\bx=H\}, 
\]
and ${\cal H}_{++}$, ${\cal H}_+$ if we want to  emphasize the case $D=\Rpp$.
We denote by $\|\cdot\|$ the $\ell_1$ norm in $\R^n$.
For the orthant, we take $\balpha=\mathbf0$ in the
lower-boundary condition below.
\par

The feasible set ${\cal H}_D$ is bounded but not closed. 
 Its closure ${\cal H}_{\overline D}$ is compact. We reinforce the significance of the problem (\ref{eq:system}) by observing that if $\bbf$ is the gradient of  a potential $\Phi$, the latter need not have a finite continuous extension
to ${\cal H}_{\overline D}$.
Consequently, the usual compact-set form of Weierstrass's theorem cannot
always be applied directly to \eqref{eq:optimization} to obtain a solution of (\ref{eq:lagrange}). It cannot, at least, be applied naively. Indeed, for fields proportional
to gradients (i.e., such that $\bbf(\bx)=\mu(\bx)\nabla \Phi(\bx)$, with a continuous $\mu:D\to]0,+\infty[ $), an existence argument involving maximization of $\Phi$ on compact truncations of  the feasible set ${\cal H}_D$ is discussed in Section~\ref{subsec:maxima}.
\par

For a continuous field $\bbf:D\to\Rpp$, we impose the following
boundary conditions: the lower condition in the orthant, and both
conditions on a bounded open box.
\par

\subsection*{Lower-boundary condition $(B_\ell)$.}
For every convergent sequence $(\bx^k)_{k\in\N}$ of points of $D$
with limit  $\bx$, and every $i$, assume
\begin{equation}
\begin{cases}
f_i(\bx^k)\longrightarrow+\infty,&\text{if }x_i=\alpha_i,\\
\bigl(f_i(\bx^k)\bigr)_{k\in \N}\text{ is bounded},&\text{if }x_i>\alpha_i,
\end{cases}
\tag{$B_\ell$}\label{eq:W5D}
\end{equation}

If $D=\Rpp$, the first clause of this condition was introduced by  Wald \cite{Wald34} as condition (5)\footnote{See the English translation of Wald's original article in \cite[p.289]{BG}}
together with the companion assumption (4) that each component $f_i$ of $\bbf$ is defined and continuous on $\{\bx\in\R_+^n: \, x_i>0\}$. The weaker formulation we adopt follows Hildenbrand \cite{Hildenbrand98}. 

\medskip
For the orthant case (\ref{eq:W5D}) is the only condition to consider, whereas for  a bounded open box, we supplement (\ref{eq:W5D}) with a corresponding condition at the upper endpoints.

\subsection*{Upper-boundary condition $(B^u)$.}

For every convergent sequence $(\bx^k)_{k\in\N}$ of points of $D$
with limit  $\bx$, and every $i$, assume

\begin{equation}
\begin{cases}
f_i(\bx^k)\longrightarrow0,&\text{if }x_i=\beta_i,\\
\bigl(f_i(\bx^k)\bigr)_{k\in\N}\text{ is bounded away from zero},
&\text{if }x_i<\beta_i.
\end{cases}
\tag{$B^u$}\label{eq:W7D}
\end{equation}
The expression \emph{bounded away from zero} means that some $m>0$ exists such that
$f_i(\bx^k)\geq m$ for every $k$. Equivalently, the sequence $(1/f_i(\bx^k))_{k\in\N}$ is
bounded.

Both conditions concern simultaneous approaches to the
boundary. When $\alpha_i<x_i<\beta_i$, they require the sequence $\bigl(f_i(\bx^k)\bigr)_k$ to
remain bounded above and bounded away from zero, even if other coordinates
approach their endpoints. They do not require this sequence to converge.

The core of the paper consists in proving the following theorem. 

\begin{theorem}
\label{thm:existence}\label{thm:box}
Let $\ba\in\Rpp$, and let $\bbf:D\to\Rpp$ be continuous. Suppose that
one of the following sets of assumptions holds:
\begin{enumerate}
\renewcommand{\theenumi}{\roman{enumi}}
\renewcommand{\labelenumi}{(\theenumi)}
\item\label{case:orthant} $D=\Rpp$, $H>0$, and $\bbf$ satisfies
\eqref{eq:W5D}, with $\balpha=\mathbf0$.
\item\label{case:box} $D=\prod_i]\alpha_i,\beta_i[$ has finite
endpoints, \eqref{eq:boxbudget} holds, and $\bbf$ satisfies
\eqref{eq:W5D} and \eqref{eq:W7D}.
\end{enumerate}
Then there exist $\lambda>0$ and a point $\bx^*$, belonging to ${\cal H}_{++}$ in case (i) and to ${\cal H}_D$ in case (ii), such that
\begin{equation}
\bbf(\bx^*)=\lambda\ba.
\label{eq:field}
\end{equation}
Equivalently, system \eqref{eq:system} has a solution in $D$.
\end{theorem}
\par
This theorem admits a refinement if we replace the boundary conditions with the following ones concerning the ratios of the components of $\bbf$.

\paragraph{A rescaling-invariant refinement.}
We consider the following ratio conditions on $\bbf$,  denoted by (\ref{eq:Rlower}) and (\ref{eq:Rupper}).

\noindent
-- For every convergent
sequence $(\bx^k)_{k\in\N}$ of points of  $D$ with limit
$\bx$, and every pair of distinct indices $i,j$, one has
\begin{align}
x_i=\alpha_i,\quad x_j>\alpha_j
&\quad\Longrightarrow\quad
\frac{f_i(\bx^k)}{f_j(\bx^k)}\longrightarrow+\infty,
\tag{$R_\ell$}\label{eq:Rlower}.
\end{align}

\noindent
-- For every convergent
sequence $(\bx^k)_{k\in\N}$ of points of  $D$ with limit
$\bx$, and every pair of distinct indices $i,j$, one has
\begin{align}
x_i=\beta_i,\quad x_j<\beta_j
&\quad\Longrightarrow\quad
\frac{f_i(\bx^k)}{f_j(\bx^k)}\longrightarrow0.
\tag{$R^u$}\label{eq:Rupper}
\end{align}

In the orthant, only \eqref{eq:Rlower} is used, with $\alpha_i=0$.
In the bounded-box case, once the lower ratio condition is imposed, the upper ratio condition is equivalent to its restriction to $\alpha_j<x_j<\beta_j$. Indeed, when $x_j=\alpha_j$, the required conclusion follows from the lower condition by interchanging the indices and taking reciprocals.

Condition \eqref{eq:W5D} implies \eqref{eq:Rlower}, and
\eqref{eq:W7D} implies \eqref{eq:Rupper}. 
In the bounded-box case,
Example~\ref{ex:rescaling}  provides   an illustration that
the converse implications are not true even within the class of gradients of strictly concave potentials. 

\medskip
The mentioned refinement of Theorem \ref{thm:box} is the following.
\begin{theorem}\label{prop:ratios}
In the box case of Theorem~\ref{thm:box}, \eqref{eq:W5D} and
\eqref{eq:W7D} may be replaced by \eqref{eq:Rlower} and
\eqref{eq:Rupper}. In the orthant case, \eqref{eq:Rlower} may replace
\eqref{eq:W5D}.
\end{theorem}
The next two sections develop complementary approaches to the existence
problem. Section~\ref{sec:miranda} proves the orthant case of
Theorem~\ref{thm:existence} using the Poincar\'e--Miranda multidimensional intermediate value theorem. Its distinctive feature is a change of variables that makes the hyperplane equation hold automatically: the normalized components of the new vector determine a feasible point, while its \(\ell_1\) norm equals the multiplier at a solution. The original system is thereby transformed into a
zero-finding problem for a continuous map, to which the intermediate
value theorem applies through suitable signs on opposite faces of a box.
Section~\ref{sec:hs} proves both cases by the Hartman--Stampacchia
variational
principle on compact truncations of the feasible set.
 Budget-preserving
changes in two coordinates translate the variational inequality into
comparisons between the corresponding components of the field; the
boundary assumptions then exclude limits on the boundary of $D$. This
argument makes explicit the role of the boundary conditions in both
domains; the same comparisons yield
Theorem~\ref{prop:ratios}.

The finite-dimensional Hartman--Stampacchia and Poincar\'e--Miranda
theorems are both equivalent to Brouwer's fixed-point theorem; see,
respectively, Gourdel et al.~\cite[Section~4.1]{Gourdel} and
Miranda~\cite{Miranda}, as well as
Mawhin~\cite[Theorem~4 and Remarks~2--3]{Mawhin}. The interest of the
two proofs lies in the different constructions
through which this common existence principle is applied to our problem.\par

The connection between equilibrium existence and variational
inequalities is also explicit in John's reconsideration of Wald's
argument \cite[Section~3, pp.~421--422]{John}, which invokes the
Hartman--Stampacchia theorem. Here the same principle is applied
to compact truncations of an open budget section, with the boundary
conditions ensuring that a solution is obtained in the original
feasible set.

Finally, if we seek a solution of \((S)\) for a fixed admissible pair \((\mathbf a,H)\), rather than for every such pair as in Theorem~\ref{thm:existence}, the proofs  will show that it suffices to impose the boundary conditions only along convergent sequences of points in the hyperplane section $\{\bx\in D:\, \ba\cdot\bx= H\}$. Under this interpretation, the boundary conditions become properties of the triple \((\bbf,\mathbf a,H)\), rather than of the field \(\bbf\) alone.

\section{A proof using the multidimensional intermediate value theorem}
\label{sec:miranda}

For the orthant case of Theorem~\ref{thm:existence}, a change of variables
transforms \eqref{eq:system} into a zero-finding problem for a continuous
$\R^n$-valued map. We use the following  theorem to which the names of Bernard Bolzano, Henri Poincar\'e, and Carlo Miranda can be associated; see
Kulpa~\cite{Kulpa} for historical background.
\par

\begin{miranda}
Let $\bF:Q\to\R^n$ be a continuous vector field on the closed box
$Q=\prod_{i=1}^n[\gamma_i,\delta_i]$. Suppose that, for each $i$,
\[
F_i(\bz)\geq0\quad\text{when }z_i=\gamma_i,
\qquad
F_i(\bz)\leq0\quad\text{when }z_i=\delta_i.
\]
Then $\bF$ has a zero in $Q$.
\end{miranda}

Recall that we are adopting the $\ell_1$ norm in $\R^n$ denoting it by $\|\cdot\|$. Consider the map  defined as follows

\begin{equation}
\bz\in\R^n_{++}\mapsto \bx(\bz)\in{\cal H}_{++}, \qquad 
x_i(\bz)=\frac{H z_i}{a_i \|\bz\|},
\qquad i=1,\ldots,n.
\label{eq:change}
\end{equation}
With the help of this, now define the continuous map $\bF$ on $\R^n_{++}$ by setting
\begin{equation}
F_i(\bz)=\frac{f_i(\bx(\bz))}{a_i}-\|\bz\|,
\qquad i=1,\ldots,n,
\label{eq:F}
\end{equation}
and observe that if $\bF(\bz^*)=0$, then
\[
\frac{f_i(\bx(\bz^*))}{a_i}=\|\bz^*\|
\qquad\text{for every }i.
\]
Therefore
\,$
\bx^*=\bx(\bz^*),\, \lambda=\|\bz^*\|>0
$
satisfy
\[
\ba\cdot\bx^*=H,\qquad \bbf(\bx^*)=\lambda\ba.
\]
Conversely, if $\bx^*\gg0$ and $\lambda>0$ satisfy these two equations,
set
\,$
z_i^*=\frac{\lambda a_i x_i^*}{H}.$

Then
\[
\|\bz^*\|
=\frac{\lambda}{H}\ba\cdot \bx^*
=\lambda,
\qquad
x_i(\bz^*)
=\frac{H(\lambda a_i x_i^*/H)}{a_i\lambda}
=x_i^*,
\]
and hence $\bF(\bz^*)=0$. 

\noindent
The transformation  (\ref{eq:change}) therefore gives an exact
reformulation of the problem, as we record in the following lemma.

\begin{lemma}[An exact reformulation]\label{lem:change}
The  zeros of the map $\bF$ defined in (\ref{eq:F}) are in one-to-one correspondence
with pairs $(\bx,\lambda)\in{\cal H}_{++}\times]0,\infty[$ satisfying
$\bbf(\bx)=\lambda\ba$. The correspondence and its inverse are
\[
\bz\longmapsto\bigl(\bx(\bz),\|\bz\|\bigr),
\qquad
(\bx,\lambda)\longmapsto
\left(\frac{\lambda a_1x_1}{H},\ldots,
      \frac{\lambda a_nx_n}{H}\right).
\]
\end{lemma}
Observe that the transformation \eqref{eq:change} has a simple \lq\lq economic\rq\rq\, interpretation. The normalized components
$z_i/\|\bz\|$ are exactly the expenditure shares $a_ix_i/H$ and therefore
determine the feasible bundle. The norm $\|\bz\|$ specifies a candidate
multiplier, which becomes the actual multiplier when $\bF(\bz)=0$.
Thus the new vector $\bz$ represents both a feasible bundle and a candidate multiplier.
\par

\subsection*{Proof of the orthant case of Theorem~\ref{thm:existence}}

To apply the Poincar\'e--Miranda theorem we  seek $0<\gamma<\delta$ such that $\bF$ has the required
opposite signs on the faces of
$
Q_{\gamma,\delta}=[\gamma,\delta]^n.
$

\begin{claim}
For each coordinate $i$, the function $f_i$ is bounded over the set $\{\bx\in {\cal H}_{++}:  x_i\geq\frac{H}{na_i}\}$.
\end{claim}
\begin{proof}

To prove this, suppose on the contrary that for every $k\in \N$ we can find $\bx^k\in{\cal H}_{++}$ such that
\[
x_i^k\geq\frac{H}{na_i},
\qquad
{f_i(\bx^k)}>k.
\]
Compactness of ${\cal H}_+$ provides a convergent subsequence,
which we continue to denote by $\bx^k$, with limit
${\bx}\in{\cal H}_+$. As $k\to\infty$ we get
\[
 x_i\geq\frac{H}{na_i}>0.
\]
Hence, the boundedness clause of \eqref{eq:W5D} says that $f_i(\bx^k)$ remains
bounded, contradicting its construction. This proves the claim.
\end{proof}

 Let   $M_i>0$ be a constant such that
\begin{equation}
f_i(\bx)\leq M_i
\quad\text{for every }\bx\in{\cal H}_{++}
\text{ with }x_i\geq\frac{H}{na_i}.
\label{eq:uniformbound}
\end{equation}
Now fix
\begin{equation}
\delta>\max_{1\leq i\leq n}\frac{M_i}{a_i}.
\label{eq:R}
\end{equation}
The number $\gamma$ will be chosen later; for the upper faces any $\gamma\in]0,\delta[$ works.
\begin{claim}
For every $\gamma\in ]0,\delta[$, the following is true: \begin{equation}
F_i(\bz)<0
\quad\text{whenever }\bz\in Q_{\gamma,\delta}
\text{ with }z_i=\delta, \text{ and }
\, i=1,\ldots,n.
\label{eq:upperfaces}
\end{equation}
\end{claim}
\begin{proof}

Consider a point
$\bz\in [\gamma, \delta]^n$ on the upper $i$th face, so that $z_i=\delta$.
Since $
\|\bz\|\leq n\delta,
$
we have
\[
x_i(\bz)=\frac{H\delta}{a_i \|\bz\|}
\geq\frac{H}{na_i}.
\]
The bound \eqref{eq:uniformbound} applies. Also, $\|\bz\|\geq z_i=\delta$.
Using \eqref{eq:F} and \eqref{eq:R}, we obtain
\[
F_i(\bz)
\leq \frac{M_i}{a_i}-\|\bz\|
\leq \frac{M_i}{a_i}-\delta
<0.
\]
\end{proof}

\noindent
For the lower faces we have the following claim.

\begin{claim}
For every coordinate $i$, we can find $\eta_i\in]0,\delta[$ such that

\begin{equation}
F_i(\bz)>0
\quad\text{whenever } 0<\gamma\le\eta_i,\, \bz\in Q_{\gamma,\delta},
\text{ and }z_i=\gamma.
\label{eq:lowerfaces}
\end{equation}
\end{claim}

\begin{proof}
If the claim were false for the coordinate $i$,
there would be a sequence $\gamma_k \downarrow 0$ and a sequence of points
$\bz^k$ such that
\[
\bz^k\in[\gamma_k,\delta]^n,\qquad
z_i^k=\gamma_k,\qquad
F_i(\bz^k)\leq0.
\]
Write
\,$
\bx^k=\bx(\bz^k).$
Each $\bx^k$ belongs to ${\cal H}_{++}$. By compactness of ${\cal H}_{+}$,
after passing to a subsequence we may also assume
\[
\bx^k\longrightarrow{\bx}\in{\cal H}_{+}.
\]
The inequality $F_i(\bz^k)\leq0$ yields
\begin{equation}
\frac{f_i(\bx^k)}{a_i}\leq \|\bz^k\|\leq n\delta.
\label{eq:lowercontradictionbound}
\end{equation}
First, the $i$th coordinate of the limit cannot vanish:
\medskip
If $ x_i=0$, the divergence clause of \eqref{eq:W5D} gives
$f_i(\bx^k)\to+\infty$, contradicting
\eqref{eq:lowercontradictionbound}. Hence
$
 x_i>0.
$

\noindent
Second, every other limit coordinate is also strictly positive. Indeed,
\[
z_j^k\geq \gamma_k = z_i^k
\qquad\text{for every }j.
\]
By \eqref{eq:change},
\[
a_jx_j^k=\frac{Hz_j^k}{\|\bz^k\|}
\geq\frac{Hz_i^k}{\|\bz^k\|}
=a_ix_i^k.
\]
Passing to the limit gives
\[
a_j x_j\geq a_i x_i>0.
\]
Thus
\[
{\bx}\in{\cal H}_{++}.
\]

Now, 
from $z_i^k=\gamma_k$ and \eqref{eq:change}, we get
\[
\|\bz^k\|=\frac{H\gamma_k}{a_ix_i^k}\longrightarrow 0, \mbox{ as } k\to \infty.
\]

Finally, continuity and strict positivity of $\bbf$ imply
\[
\frac{f_i(\bx^k)}{a_i}
\longrightarrow
\frac{f_i({\bx})}{a_i}>0,
\]
and hence we obtain
\[
F_i(\bz^k)
=\frac{f_i(\bx^k)}{a_i}-\|\bz^k\|
\longrightarrow
\frac{f_i({\bx})}{a_i}>0.
\]
This contradicts $F_i(\bz^k)\leq0$ for every $k$.
\end{proof}

\noindent
Finally, for the choice
\,$
0<\gamma<
\min\{\eta_1,\ldots,\eta_n\},
$\,
the map $\bF$ 
on the set
\,$
Q=[\gamma,\delta]^n
$
is continuous and satisfies, for every $i$,
\[
\begin{cases}
F_i(\bz)>0,&z_i=\gamma,\\
F_i(\bz)<0,&z_i=\delta.
\end{cases}
\]
The Poincar\'e--Miranda theorem provides a point $\bz^*\in Q$ such that
\,$
F_1(\bz^*)=\cdots=F_n(\bz^*)=0,
$
hence  $\bx(\bz^*)\in\R^n_{++}$  solves
\eqref{eq:system}.\qed

As already observed, the normalization \eqref{eq:change} automatically enforces the budget
equation and positivity in the orthant. For a general bounded box,
upper coordinate restrictions would impose additional constraints on the
normalized variables. The present construction therefore does not directly
give an alternative proof of Theorem~\ref{thm:box} $(ii)$.
\par

\section{An existence proof by variational inequalities}
\label{sec:hs}

The finite-dimensional Hartman--Stampacchia theorem
\cite[Lemma~3.1]{HartmanStampacchia} can be stated as follows.

\begin{hs}
Let $C\subseteq\R^n$ be nonempty, compact, and convex, and let
$\bbf:C\to\R^n$ be continuous. Then there is $\bx^*\in C$ such that
\begin{equation}
(\bc-\bx^*)\cdot\bbf(\bx^*)\leq0
\qquad\text{for every }\bc\in C.
\label{eq:VI}
\end{equation}
\end{hs}

This variational inequality says that no feasible displacement has a
positive scalar product with the field at $\bx^*$. 
When \(\bbf=\nabla\Phi\), this is a first-order necessary condition satisfied by a maximizer of \(\Phi\) over a convex set, which need not be open.

\subsection*{Proof of Theorem~\ref{thm:box}: the box case}

For the proof we first state the following lemma, where by $\bone$ we denote the vector with all components equal to $1$. Vector inequalities
are understood coordinatewise. 
\begin{lemma}
For $\varepsilon>0$, let
\,$
C_D(\varepsilon)=
\{\bx\in\R^n:\ba\cdot\bx=H,\quad
\balpha+\varepsilon\bone\leq\bx\leq\bbeta-\varepsilon\bone\}.
$
Suppose that the point
$\bx^*\in C_D(\varepsilon)$  satisfies $\balpha+\varepsilon\bone<\bx^*<\bbeta-\varepsilon\bone$, and solves the variational inequality
\[
(\bc-\bx^*)\cdot\bbf(\bx^*)\leq0
\qquad\text{for every }\bc\in C_D(\varepsilon).
\]
Under these conditions,
$$
\frac{f_i(\bx^*)}{a_i}=\frac{f_j(\bx^*)}{a_j}
\qquad\text{for every }i,j\in\{1,\ldots,n\}.
$$
\end{lemma}

\begin{proof}
Fix distinct indices $i,j$ and define
\[
\bc^\pm=\bx^*\pm t\left(\frac{\be_i}{a_i}-\frac{\be_j}{a_j}\right),
\]
where $\be_i$ is the $i$th coordinate vector and
\begin{align*}
0<t\leq\min\bigl\{&a_i(x_i^*-\alpha_i-\varepsilon),\quad
a_i(\beta_i-\varepsilon-x_i^*),\\
&a_j(x_j^*-\alpha_j-\varepsilon),\quad
a_j(\beta_j-\varepsilon-x_j^*)\bigr\}.
\end{align*}
Every quantity in this minimum is strictly positive, so such a $t$ exists.
 The bound on $t$ ensures that both points 
$\bc^+,\bc^-\in C_D(\varepsilon)$.
Applying the variational inequality at these two points gives the assertion.
\end{proof}

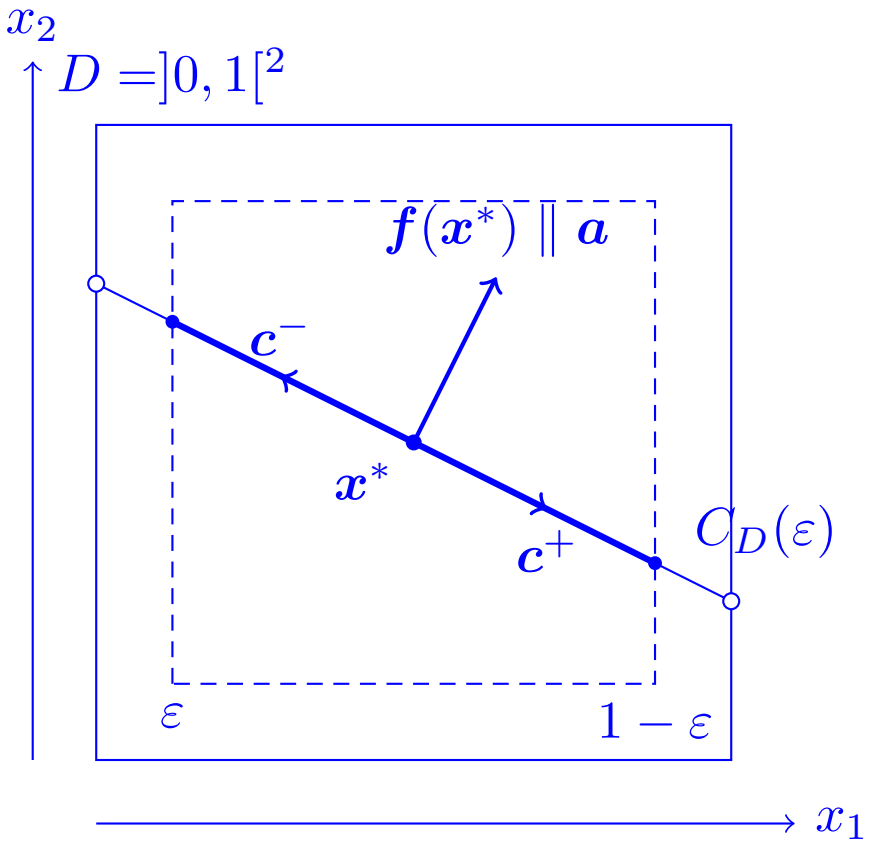
\begin{figure}[htbp]
\centering\color{black}
\begin{tikzpicture}[x=4.2cm,y=4.2cm,every node/.style={text=blue,font=\small}]
\draw[blue] (0,0) rectangle (1,1);
\draw[blue,densely dashed] (.12,.12) rectangle (.88,.88);
\draw[blue,thin] (0,.75)--(1,.25);
\draw[blue,very thick] (.12,.69)--(.88,.31);
\draw[blue,fill=white] (0,.75) circle (1.5pt);
\draw[blue,fill=white] (1,.25) circle (1.5pt);
\fill[blue] (.12,.69) circle (1.3pt);
\fill[blue] (.88,.31) circle (1.3pt);
\draw[blue,->,thick] (.5,.5)--(.29,.605);
\draw[blue,->,thick] (.5,.5)--(.71,.395);
\fill[blue] (.5,.5) circle (1.5pt);
\node[below left] at (.5,.5) {$\bx^*$};
\node[above] at (.29,.605) {$\bc^-$};
\node[below] at (.71,.395) {$\bc^+$};
\draw[blue,->,thick] (.5,.5)--(.63,.76);
\node[above] at (.63,.76) {$\bbf(\bx^*)\parallel\ba$};
\node[right] at (.91,.36) {$C_D(\varepsilon)$};
\node[above] at (.12,1) {$D=]0,1[^2$};
\node[below] at (.12,.12) {$\varepsilon$};
\node[below] at (.88,.12) {$1-\varepsilon$};
\draw[blue,->] (0,-.1)--(1.1,-.1) node[right] {$x_1$};
\draw[blue,->] (-.1,0)--(-.1,1.1) node[above] {$x_2$};
\end{tikzpicture}
\caption{Geometry of the lemma, illustrated for $\ba=(1,2)$
and $H=3/2$. The thick segment is $C_D(\varepsilon)$, within the open
budget segment. At an interior point satisfying the variational inequality,
feasible transfers in both directions force the field to be normal to the
budget line.}
\label{fig:transfers}
\end{figure}
\par

\noindent
We now proceed to determine $\varepsilon$ and $\bx^*$ so that the lemma
can be applied.

\noindent
Note that if $0<\varepsilon<\frac12\min_i(\beta_i-\alpha_i)$, the set
$C_D(\varepsilon)$ is nonempty if and only if
\begin{equation}
\ba\cdot\balpha+\varepsilon\|\ba\|
\leq H\leq
\ba\cdot\bbeta-\varepsilon\|\ba\|.
\label{boxproof:nonempty}
\end{equation}

Choose a decreasing sequence $\varepsilon_k\downarrow0$ such that
\begin{equation}
0<\varepsilon_k<\bar\varepsilon:=\min\left\{
\frac12\min_i(\beta_i-\alpha_i),\quad
\frac{H-\ba\cdot\balpha}{\|\ba\|},\quad
\frac{\ba\cdot\bbeta-H}{\|\ba\|}
\right\}.
\label{boxproof:epsilon}
\end{equation}
All three quantities defining $\bar\varepsilon$ are strictly positive.
Set
\[
C_D^k=C_D(\varepsilon_k)
=\{\bx\in\R^n:\ba\cdot\bx=H,\quad
\balpha+\varepsilon_k\bone\leq\bx\leq\bbeta-\varepsilon_k\bone\}.
\]
Each $C_D^k$ is a nonempty compact convex subset of $D$.
By the Hartman--Stampacchia theorem, we can choose $\bx^k\in C_D^k$ such that
\begin{equation}
(\bc-\bx^k)\cdot\bbf(\bx^k)\leq0
\qquad\text{for every }\bc\in C_D^k.
\label{boxproof:VI}
\end{equation}

The sequence $(\bx^k)_{k\in\mathbb N}$ is contained in the compact set ${\cal H}_{\overline D}$.
Passing to a subsequence and relabeling its terms and the corresponding
$\varepsilon_k$ together, we may assume that
\[
\bx^k\longrightarrow\bx\in\overline D,
\qquad \ba\cdot\bx=H,
\qquad \varepsilon_k\downarrow0.
\]
We shall prove that $\bx\in D$ by excluding the two possible types of
boundary coordinates separately.

\begin{claim}\label{primo claim}
$x_i>\alpha_i$ for every $i$.
\end{claim}
\begin{proof}
Suppose that $x_i=\alpha_i$ for some $i$.
Since $\ba\cdot\bx=H>\ba\cdot\balpha$ and
$\bx\geq\balpha$, there must exist an index $j$ such that
$x_j>\alpha_j$. Necessarily $j\neq i$.

Since
\[
\beta_i-\varepsilon_k-x_i^k\longrightarrow\beta_i-\alpha_i>0,
\qquad
x_j^k-\alpha_j-\varepsilon_k\longrightarrow x_j-\alpha_j>0,
\]
there is $k_0$ such that, for every $k\geq k_0$,
\[
x_i^k<\beta_i-\varepsilon_k,
\qquad x_j^k>\alpha_j+\varepsilon_k.
\]

Fix such a $k$ and consider
\[
\bc(t)=\bx^k+t\left(\frac{\be_i}{a_i}-\frac{\be_j}{a_j}\right),
\]
where
\begin{equation}
0<t\leq\min\{a_i(\beta_i-\varepsilon_k-x_i^k),\quad
a_j(x_j^k-\alpha_j-\varepsilon_k)\}.
\label{boxproof:lowerstep}
\end{equation}
The choice of $t$ gives $\bc(t)\in C_D^k$.
Applying \eqref{boxproof:VI} at this point gives
\begin{equation}
\frac{f_i(\bx^k)}{a_i}\leq\frac{f_j(\bx^k)}{a_j}
\qquad(k\geq k_0).
\label{boxproof:lowercomparison}
\end{equation}
But $x_i=\alpha_i$, so (\ref{eq:W5D}) implies that the left side
tends to $+\infty$. Since $x_j>\alpha_j$, the same assumption implies
that the right side remains bounded. This contradicts
\eqref{boxproof:lowercomparison} and proves Claim \ref{primo claim}.
\end{proof}
Symmetrically we have
\begin{claim}\label{secondo claim}
$x_i<\beta_i$ for every $i$.
\end{claim}

\begin{proof}
Suppose that $x_i=\beta_i$ for some $i$.
Since $\ba\cdot\bx=H<\ba\cdot\bbeta$ and
$\bx\leq\bbeta$, there must exist an index $j$ such that
$x_j<\beta_j$. Again $j\neq i$.

Since
\[
x_i^k-\alpha_i-\varepsilon_k\longrightarrow\beta_i-\alpha_i>0,
\qquad
\beta_j-\varepsilon_k-x_j^k\longrightarrow\beta_j-x_j>0,
\]
there is $k_1$ such that, for every $k\geq k_1$,
\[
x_i^k>\alpha_i+\varepsilon_k,
\qquad x_j^k<\beta_j-\varepsilon_k.
\]

Fix such a $k$ and define
\[
\bc(t)=\bx^k+t\left(\frac{\be_j}{a_j}-\frac{\be_i}{a_i}\right),
\]
where
\begin{equation}
0<t\leq\min\{a_i(x_i^k-\alpha_i-\varepsilon_k),\quad
a_j(\beta_j-\varepsilon_k-x_j^k)\}.
\label{boxproof:upperstep}
\end{equation}
Hence $\bc(t)\in C_D^k$.
The variational inequality \eqref{boxproof:VI} now yields
\begin{equation}
\frac{f_j(\bx^k)}{a_j}\leq\frac{f_i(\bx^k)}{a_i}
\qquad(k\geq k_1).
\label{boxproof:uppercomparison}
\end{equation}
Since $x_i=\beta_i$, assumption (\ref{eq:W7D})  gives
$f_i(\bx^k)\longrightarrow0$. Since $x_j<\beta_j$, the same assumption
provides some $m_j>0$ such that $f_j(\bx^k)\geq m_j$ for every $k$.
Thus \eqref{boxproof:uppercomparison} implies
\[
0<\frac{m_j}{a_j}\leq\frac{f_j(\bx^k)}{a_j}
\leq\frac{f_i(\bx^k)}{a_i}\longrightarrow0,
\]
a contradiction. This proves Claim~\ref{secondo claim}.
\end{proof}

\noindent\textit{Completion of the proof.}
Claims~\ref{primo claim} and~\ref{secondo claim} show that $\bx\in D$. We finally check that the
approximating points themselves satisfy the strict inequalities required
by the lemma. Set
\[
\delta=\frac13\min_{1\leq i\leq n}
\{x_i-\alpha_i,\ \beta_i-x_i\}>0.
\]
Since $\bx^k\to\bx$ and $\varepsilon_k\to0$, there is $k_2$ such that
for every $k\geq k_2$ and every $i$,
\[
|x_i^k-x_i|<\delta,\qquad \varepsilon_k<\delta.
\]
Consequently,
\[
x_i^k>x_i-\delta\geq\alpha_i+2\delta
>\alpha_i+\varepsilon_k
\]
and
\[
x_i^k<x_i+\delta\leq\beta_i-2\delta
<\beta_i-\varepsilon_k.
\]
For any such $k$, apply the lemma with $\varepsilon=\varepsilon_k$ and
$\bx^*=\bx^k$. We obtain
\[
\frac{f_1(\bx^k)}{a_1}=\cdots=\frac{f_n(\bx^k)}{a_n}
=:\lambda_k>0.
\]
Together with $\ba\cdot\bx^k=H$, this proves that $\bx^k$ solves
\eqref{eq:system}. Thus any sufficiently late term of the relabeled
subsequence supplies the required solution. By continuity of $\bbf$
at $\bx$, the limit $\bx$ also solves \eqref{eq:system}, with
multiplier $\lambda=f_1(\bx)/a_1>0$.\hfill$\square$

\subsection*{The orthant case of Theorem~\ref{thm:existence}}
The same argument proves the positive-orthant result. Set \(\alpha_i=0\) for every \(i\) and omit all upper-coordinate restrictions. The truncated sets then become
\[ C(\varepsilon)=\{\mathbf x\in\mathbb R^n: \mathbf a\cdot\mathbf x=H,\ \mathbf x\geq\varepsilon\mathbf1\}, \]
which are nonempty whenever \(\varepsilon\sum_i a_i\leq H\). The closed feasible set remains compact, since every feasible coordinate satisfies \(0\leq x_i\leq H/a_i\). In the preliminary lemma and in Claim \ref{primo claim}, the restrictions on transfer sizes involving upper endpoints are omitted. Only condition (\ref{eq:W5D}) is needed, while Claim \ref{secondo claim} and assumption (\ref{eq:W7D}) are unnecessary. The final application of the lemma proceeds unchanged.\qed

\subsection*{Proof of the refinement using ratios}
\begin{proof}[proof of Theorem \ref{prop:ratios}]
Use the same compact truncations and variational-inequality solutions
$\bx^k\to\bx$ as above. If $x_i=\alpha_i$, choose $j$ with
$x_j>\alpha_j$ as in Claim~\ref{primo claim}. The feasible transfer gives
$f_i(\bx^k)/f_j(\bx^k)\leq a_i/a_j$ for all sufficiently large $k$, contradicting \eqref{eq:Rlower}.
Thus all coordinates are strictly above their lower endpoints.
In the box case, if $x_i=\beta_i$, choose $j$ with $x_j<\beta_j$
as in Claim~\ref{secondo claim}. The  reverse transfer gives
$f_i(\bx^k)/f_j(\bx^k)\geq a_i/a_j$, contradicting \eqref{eq:Rupper}. The original completion of the proof
now applies.
\end{proof}

\section{Why the bounded-away-from-zero and boundedness clauses matter}

The counterexamples of Basile and Tonin~\cite{Basile} show that the
coordinatewise  conditions on  partial derivatives introduced by
Amoroso~\cite{Amoroso}
need not control simultaneous boundary approaches. Our assumptions
impose such control and also constrain components whose coordinates
stay away from the relevant endpoints. 
The following example explains the role of the bounded-away-from-zero clause of \eqref{eq:W7D} in Theorem~\ref{thm:box}.
The example
satisfies
 \eqref{eq:W5D} and the upper-end vanishing requirement of \eqref{eq:W7D}.\footnote{In the orthant,  the following simple example isolates the role of the boundedness
clause  of $(B_\ell)$. On
$\R^2_{++}$, let
\[
f_1(\bx)=\frac1{x_1}+\frac1{x_2^2},\qquad
f_2(\bx)=\frac1{x_2},\qquad \ba=(1,1),\quad H=1.
\]
Both own-coordinate divergences hold, but $f_1$ is unbounded as
$\bx\to(1,0)$. On the budget line, $0<x_2<1$ and
$f_1>x_2^{-2}>x_2^{-1}=f_2$, so \eqref{eq:system} has no solution.
}
   A 
 symmetric observation concerning the boundedness clause of \eqref{eq:W5D} can be made by means of the same example
\par

\begin{example}\label{ex:upperfailure}
On $D=]0,1[^2$, define
\[
\begin{aligned}
f_1(x_1,x_2)&=\left[\frac1{x_1}-2\right]^+
                 +(1-x_1)(1-x_2),\\
f_2(x_1,x_2)&=\frac{1-x_2}{x_2},
\end{aligned}
\qquad
\ba=(1,1),\qquad H=\frac32,
\]
where $[r]^+=\max\{r,0\}$ denotes the positive part of $r$.
The field is continuous and strictly positive on $D$.

The system \eqref{eq:system} has no solution in $D$. Indeed, the path
\[
\bx(t)=\left(\frac12+t,1-t\right),
\qquad 0<t<\frac12,
\]
parametrizes the entire feasible set. Along this path,
\[
f_1(\bx(t))=\left(\frac12-t\right)t,
\qquad
f_2(\bx(t))=\frac{t}{1-t}.
\]
Thus $f_1(\bx(t))=f_2(\bx(t))$ would require
\[
\left(\frac12-t\right)(1-t)=1,
\]
whereas the product on the left is strictly less than $1$ for every
$t\in]0,1/2[$.

Nevertheless, the field satisfies the whole of \eqref{eq:W5D} and the
first clause of \eqref{eq:W7D}.

\smallskip
\noindent\emph{Verification of \eqref{eq:W5D}.}
To verify this condition, observe that
\[
\left[\frac1{x_1}-2\right]^+
\leq f_1(\bx)
\leq\left[\frac1{x_1}-2\right]^++1,
\qquad
f_2(\bx)=\frac1{x_2}-1.
\]
Along any sequence $\bx^k\to{\bx}\in[0,1]^2$, with $\bx^k\in D$,
these formulas imply that $f_i(\bx^k)\to+\infty$ if $ x_i=0$,
while $\bigl(f_i(\bx^k)\bigr)_k$ is bounded if $ x_i>0$,
independently of the behavior of the other coordinate.

\smallskip
\noindent\emph{The two clauses of \eqref{eq:W7D}.}
The first clause holds. If $x_1^k\to1$, then $x_1^k>1/2$ eventually,
and
\[
0<f_1(\bx^k)=(1-x_1^k)(1-x_2^k)\leq1-x_1^k\longrightarrow0.
\]
If $x_2^k\to1$, then
$f_2(\bx^k)=(1-x_2^k)/x_2^k\to0$.
These conclusions hold regardless of the other coordinate.

The second clause fails. To see this, return to the feasible path above:
\[
\lim_{t\to0^+}\bx(t)
=\left(\frac12,1\right)={\bx}.
\]
Since $ x_2=1$, the first clause of \eqref{eq:W7D} requires
\[
\lim_{t\to0^+}f_2(\bx(t))=0,
\]
which holds. However, since $ x_1=1/2\in]0,1[$, the second clause
would require $f_1(\bx(t))$ to remain bounded away from zero as
$t\to0^+$. Instead,
\[
f_1(\bx(t))=\left(\frac12-t\right)t\longrightarrow0.
\]

To see the role of the boundedness clause of \eqref{eq:W5D}, define
$g_i(\bx)=1/f_i(\bone-\bx)$ on $]0,1[^2$. Reflection and reciprocation produce a field that satisfies all of \eqref{eq:W7D} and the divergence clause of \eqref{eq:W5D}, but not the boundedness clause of \eqref{eq:W5D}. Moreover, system \eqref{eq:system} with components $g_i$, $\ba=(1,1)$, and $H=1/2$ has no solution: a solution $\bx$ would give $f_1(\bone-\bx)=f_2(\bone-\bx)$ at the reflected point $\bone-\bx$, whose coordinates sum to $3/2$.\qed
\end{example}
\par

\medskip
\paragraph{Observation.}
The field in Example~\ref{ex:upperfailure} is not a gradient.
Consequently, that example does not settle the corresponding question
for gradient fields: suppose $\bbf=\nabla\Phi$, where $\Phi$ is
a $C^2$ potential with negative definite Hessian, and retain only
the first clauses of \eqref{eq:W5D} and \eqref{eq:W7D},
omitting their companion boundedness clauses.
Do these hypotheses guarantee existence?

The answer is negative also in this setting, even when \eqref{eq:W5D} is retained in full and only the companion clause of \eqref{eq:W7D} is omitted.

We omit the more computationally involved counterexample and keep Example~\ref{ex:upperfailure}, which illustrates the boundary obstruction more simply.

\section{Utility maximization and separability}
\label{sec:utility}

As noted in the introduction, this paper originates in the early attempts, during
the first phase of the mathematization of economics, to prove the existence of consumer
equilibrium.
We now return to
that setting and collect further observations concerning the case in
which the field $\bbf$ is the gradient of a consumer's utility function
$\Phi$.

\medskip
\noindent
It is elementary that {\it if $\Phi\in C^1(D)$ is concave, $\bbf=\nabla\Phi,$   and $\bx^*$ solves (\ref{eq:system}), then $\bx^*$ is a global maximizer    of $\Phi$ on the feasible budget set $\{\bx\in D:\, \ba\cdot\bx=H\}$.} Indeed, for any feasible $\by$, concavity gives
\[
\Phi(\by)\leq\Phi(\bx^*)+
\nabla\Phi(\bx^*)\cdot(\by-\bx^*)
=\Phi(\bx^*),
\]
since $\ba\cdot(\by-\bx^*)=0$. Of course, assuming also the strict concavity of $\Phi$  on the feasible set
would exclude two distinct maximizers.

So our existence theorems have immediate consequences for concave utility
maximization under a budget constraint: solvability of the multiplier equations supplies existence, and
concavity supplies global optimality. The ordinary necessary-condition
theorem for Lagrange multipliers, by itself, supplies neither step.

\subsection{Maxima without concavity}
\label{subsec:maxima}
When a field $\bbf$ is positively proportional to a gradient,
Theorem~\ref{thm:existence} admits an alternative proof involving
maximization over compact truncations. 
Suppose indeed that
$
\bbf=\mu\nabla\Phi,\qquad
\Phi\in C^1(D),\qquad
\mu:D\to]0,+\infty[\ \text{continuous},
$
and that $D$, $\ba$, $H$, and $\bbf$ satisfy the assumptions of
Theorem~\ref{thm:existence}.
We can then choose a maximizer $\bx^k$ of $\Phi$ on each of the nonempty compact
convex truncations $C_D^k$ of Section~\ref{sec:hs}, with
$\varepsilon_k\downarrow0$. Such maximizers exist by continuity and
compactness. The first-order necessary
condition gives
\[
(\bc-\bx^k)\cdot\nabla\Phi(\bx^k)\leq0
\qquad(\bc\in C_D^k).
\]
Multiplication by $\mu(\bx^k)>0$ gives precisely the variational
inequality (\ref{boxproof:VI}) for $\bbf$. Hence the argument of Section~\ref{sec:hs}
provides a convergent subsequence whose limit $\bx$ belongs to the original feasible set ${\cal H}_D$.
Relabel the subsequence and its corresponding truncations. Since
$\bx\in D$ and $\varepsilon_k\to0$,  as  in the earlier proof one gets that sufficiently late terms $\bx^k$ of the subsequence, and $\bx$ itself,
solve
\eqref{eq:system}.\qed

Note that the choice of maximizers on the truncations also gives the following
further conclusion, without any concavity assumption on the potential.

\begin{proposition}\label{prop:maxima-without-concavity}
Suppose that for the field
$\bbf:D\to\Rpp$ there exist  a continuous $\mu:D\to]0,+\infty[$, and $\Phi\in C^1(D)$ such that 
$
\bbf=\mu\nabla\Phi.$

\begin{enumerate}
\item If $D=\Rpp$, $H>0$, and $\bbf$ satisfies \eqref{eq:W5D},
then $\Phi$ has a global maximizer in ${\cal H}_{++}$.

\item If $D=\prod_i]\alpha_i,\beta_i[$ has finite endpoints, and $\bbf$ satisfies \eqref{eq:W5D} and \eqref{eq:W7D},  then, under \eqref{eq:boxbudget}, 
 $\Phi$ has a
global maximizer on ${\cal H}_D$.

\end{enumerate}
\end{proposition}
\begin{proof}
Use the maximizers $\bx^k$ and the feasible limit $\bx$ constructed
above. Every fixed $\by\in{\cal H}_{++}$ (respectively, ${\cal H}_D$) belongs to all sufficiently late
truncations. Hence $\Phi(\bx^k)\geq\Phi(\by)$ eventually, and
continuity yields
\[
\Phi(\bx)\geq\Phi(\by).
\]
Thus $\bx$ is a global maximizer on ${\cal H}_{++}$ (respectively, ${\cal H}_D$). 
\end{proof}

\noindent
{\bf Observations:}

\noindent
-- Without concavity, the maximum-existence conclusion does not
assert that every solution of the multiplier equations is a global
maximizer.

\medskip
\noindent
-- The absolute boundary conditions may hold for \(\bbf=\mu\nabla\Phi\) and fail for \(\nabla\Phi\), or conversely. 

\medskip
\noindent
-- While this alternative proof also works under the ratio assumptions, {\it it does not cover all fields admitted by our existence theorems}, as Example~\ref{ex:field} shows.
\par

\begin{example}[A field without a potential, even after rescaling]\label{ex:field}
On $\R^3_{++}$, put
\[
\bbf(\bx)=\left(\frac1{x_1}+x_2,\frac1{x_2},\frac1{x_3}\right).
\]
This field satisfies \eqref{eq:W5D}. Indeed, along a
sequence converging to a finite point of $\R^3_+$, $x_2$ remains bounded.
Each component therefore diverges when its own coordinate tends to zero
and remains bounded when that coordinate has a positive limit.

\noindent
There is no local representation of the field as $\bbf=\mu\nabla\Phi$. 

\noindent
In other words,
at no point $\bx^\circ$ of $\R^3_{++}$ do we have that $\bbf(\bx)=\mu(\bx)\nabla\Phi(\bx)$  in a neighborhood $U$ of $\bx^\circ$ where
$\mu: U\to]0,+\infty[$ is
continuous and $\Phi\in C^1(U)$.

 Otherwise, from $\Phi_{x_3}>0$, the
 level set of $\Phi$ through  $\bx^\circ$ could be written locally as $x_3=q(x_1,x_2)>0$ (say for $(x_1,x_2)\in V$, an open neighborhood of $(x^\circ_1,x^\circ_2)$).
Implicit differentiation would give, everywhere in $V$
\[
q_{x_1}(x_1,x_2)=-q(x_1,x_2)\left(\frac1{x_1}+x_2\right),
\qquad q_{x_2}(x_1,x_2)=-\frac {q(x_1,x_2)}{x_2}.
\]
Their right-hand sides are $C^1$, so $q$ is $C^2$ in $V$. However,
\[
q_{x_1x_2}(x_1,x_2)=\frac {q(x_1,x_2)}{x_1x_2},\qquad
q_{x_2x_1}(x_1,x_2)=\frac {q(x_1,x_2)}{x_1x_2}+q(x_1,x_2),
\]
 contradicting $q>0$ in $V$. 
 
 Nevertheless, Theorem~\ref{thm:existence} applies to the given field and provides a
multiplier solution for every $\ba\in\R^3_{++}$ and $H>0$.\qed
\end{example}
\par

\subsection{The separable case}

Basile and Tonin~\cite[Section~5]{Basile} show that additive separability,
together with the relevant endpoint and concavity assumptions, permits
both the establishment of Amoroso's existence claim and the completion
of his proof strategy based on induction and Bolzano's 
theorem. In the present framework, the role of separability is
particularly transparent: it makes coordinatewise endpoint conditions
control simultaneous boundary approaches.

\medskip
\noindent
Suppose
\[
\Phi(\bx)=\sum_{i=1}^n v_i(x_i),\qquad
v_i\in C^1(]\alpha_i,\beta_i[),\qquad v_i'>0,
\]
with the coordinatewise endpoint conditions

\begin{equation}
\lim_{s\downarrow\alpha_i}v_i'(s)=+\infty,\qquad
\lim_{s\uparrow\beta_i}v_i'(s)=0.
\label{separableInada}
\end{equation}
Then $f_i(\bx)=v_i'(x_i)$ satisfies both \eqref{eq:W5D} and
\eqref{eq:W7D}. Each endpoint limit depends only on the corresponding
coordinate; at an interior limit, continuity gives a finite strictly
positive limit, independently of every other coordinate. Thus
Theorem~\ref{thm:box} supplies a solution of the multiplier equations.
If every $v_i$ is strictly concave, the solution is the unique constrained
maximizer. In particular, this recovers the bounded-domain result of
Basile and Tonin~\cite[Theorem~4]{Basile}.
Analogously, for the positive orthant, with  no assumption on $v_i'$ at $+\infty$, one
recovers the
positive-orthant result of Basile and Tonin~\cite[Theorem~5]{Basile}.
We are referring  to the existence and uniqueness conclusions of their theorems;
the reconstruction of Amoroso's particular inductive proof is a separate
part of their analysis. 

\subsection{Sufficient conditions and their limits}

Consider on $D$ continuously differentiable potentials $\Phi$ with strictly positive first partial derivatives. Set $\bbf=\nabla \Phi$.
We have just pointed out the following implication

\begin{equation}
\Phi \text{ additively separable, with conditions  \eqref{separableInada} }
\\[2pt]
\Longrightarrow \bbf \text{ satisfies }\eqref{eq:W5D}\text{ and }\eqref{eq:W7D}.
\label{prima implicazione}
\end{equation}
On the other hand we have seen that
\begin{equation}
\bbf \text{ satisfies }\eqref{eq:W5D}\text{ and }\eqref{eq:W7D}
\\[2pt]
\Longrightarrow \text{the system  \eqref{eq:system} can be solved for every admissible $\ba, H$.}
\label{seconda implicazione}
\end{equation}

Recall that admissibility means $\ba\in\Rpp$ and, in the box case,
$\ba\cdot\balpha<H<\ba\cdot\bbeta$; analogous conclusions hold in the orthant, using only \eqref{eq:W5D}; we omit that case for
brevity.

\medskip
\noindent
{\it Neither implication is reversible,
even among  potentials with negative definite Hessians.}

\medskip
\noindent
To see this, let us consider the strictly concave separable potential $U:\,]0,1[^2\to \R$, where
$U(x_1,x_2)=\log x_1-x_1+\log x_2-x_2.$ The system \eqref{eq:system} relative to the gradient of $U$ can be solved since conditions \eqref{separableInada} hold. We now present two examples. The first clarifies that implication \eqref{prima implicazione} cannot be reversed

\begin{example}[A nonseparable potential satisfying both box conditions]
\label{ex:boxpotential}

On $D=]0,1[^2$, let us set
\[
\Phi(x_1,x_2)=U(x_1, x_2)
-(1-x_1)^2(1-x_2)^2.
\]
For $\{i,j\}=\{1,2\}$, the derivatives are
\[
f_i(\bx)
=\frac{1-x_i}{x_i}\bigl(1+2 x_i(1-x_j)^2\bigr)>0,
\]

and hence
\[
\frac{1-x_i}{x_i}
\le f_i(\bx)
\le 3\,\frac{1-x_i}{x_i}.
\]
Consequently, the gradient satisfies both \eqref{eq:W5D} and
\eqref{eq:W7D}.

The second derivatives are
\[
\Phi_{x_ix_i}=-\frac1{x_i^2}-2(1-x_j)^2,
\qquad
\Phi_{x_1x_2}=-4(1-x_1)(1-x_2).
\]
Hence, the nonzero mixed derivative of $\Phi$
excludes additive separability.  This proves that satisfying the two
box conditions is strictly less restrictive than additive separability
together with the endpoint conditions.\footnote{The positivity of the Hessian determinant of $\Phi$ can also be verified.}
\qed
\end{example}

The converse of \eqref{seconda implicazione} also fails, as the following example shows.

\begin{example}[Existence without \eqref{eq:W5D}\text{ and }\eqref{eq:W7D}]
\label{ex:rescaling}
On $D=]0,1[^2$, define
\[
\Phi(x_1,x_2)=\sqrt{x_1x_2}\,e^{-(x_1+x_2)/2},
\] so that, by setting  $u(s)=\frac{1-s}s$, the derivatives are
\, $
f_i(\bx)=\frac{\Phi(\bx)}{2}
u(x_i)>0.$\,
Hence the system  \eqref{eq:system} relative to the gradient of $\Phi$ can be solved for every admissible $\ba, H$ because it is identical to that for the gradient of $U$.\footnote{As in the previous example, we do not present the calculations showing that the Hessian matrix of $\Phi$ is negative definite.} Nonetheless, both $(B_\ell)$ and $(B^u)$ fail. Indeed,

\noindent
--  along $(t,t)\to(0,0)$,
\[
f_i(t,t)=\frac12e^{-t}(1-t)\longrightarrow\frac12,
\]
so the lower-end divergence in \eqref{eq:W5D} fails;

\noindent
-- along $(\frac 12, t)\to (\frac12,0)$ the function 
$f_1(\frac 12, t)$ tends to zero  violating
the bounded-away-from-zero clause of \eqref{eq:W7D}.\qed
\end{example} 

Neither
condition $(B_\ell)$ nor $(B^u)$ is necessary for the solvability of \eqref{eq:system}, even when existence and uniqueness
are required for every admissible price vector and budget.

Observe that in the previous example $\Phi=e^{U/2}$. In utility terms, the above example highlights that the boundary behavior of marginal utilities may depend on the chosen representation.
In contrast, the ratios of marginal utilities, and therefore their boundary behavior,
are unchanged under differentiable increasing transformations of utility with positive
derivative.

\noindent
In the specific example, since $\nabla\Phi=(\Phi/2)\nabla U$, the ratios of the components of
$\nabla\Phi$ equal those of $\nabla U$. Consequently, $\nabla\Phi$ satisfies \eqref{eq:Rlower} and
\eqref{eq:Rupper} although $(B_\ell)$ and $(B^u)$ fail.
Thus,
the same example also shows that the ratio assumptions  are  strictly weaker than the paired boundary conditions.


\begin{thebibliography}{99}
\raggedright

\bibitem{Amoroso}
L. Amoroso, Discussione del sistema di equazioni che definiscono
l'equilibrio del consumatore, \emph{Annali di Economia} \textbf{4}
(1928), 31--41.


\bibitem{Basile}
A. Basile and S. Tonin, An Early Existence Proof in Consumer Theory:  A Critical Reassessment of Luigi Amoroso (1928), \emph{Working Paper 02--2026 DIES UniUD},
(2026), \url{https://dies.uniud.it/it/ricerca/allegati_wp/2026/wp02_2026}

\bibitem{BG}
W. J. Baumol and S. M. Goldfeld (eds.),
\emph{Precursors in Mathematical Economics: An Anthology},
London School of Economics, Series of Reprints of Scarce Works on
Political Economy, no.~19, London, 1968.
\par



\bibitem{Gourdel}
P. Gourdel, C. Le Van, N.-S. Pham, and C. Tran Viet,
Hartman--Stampacchia theorems, Gale--Nikaid\^o--Debreu lemma,
and Brouwer and Kakutani fixed-point theorems,
\emph{J. Optim. Theory Appl.} \textbf{209} (2026), article 24.
\href{https://doi.org/10.1007/s10957-026-02971-x}{doi:10.1007/s10957-026-02971-x}.

\bibitem{HartmanStampacchia}
P. Hartman and G. Stampacchia,
On some non-linear elliptic differential-functional equations,
\emph{Acta Math.} \textbf{115} (1966), 271--310.
\href{https://doi.org/10.1007/BF02392210}{doi:10.1007/BF02392210}.

\bibitem{Hildenbrand98}
W. Hildenbrand, An exposition of Wald's existence proof,
in E. Dierker and K. Sigmund (eds.),
\emph{Karl Menger: Ergebnisse eines mathematischen Kolloquiums},
Springer-Verlag, 1998.
\par



\bibitem{JR}
G. A. Jehle and P. J. Reny, \emph{Advanced Microeconomic Theory},
Pearson, 2011.
\par



\bibitem{John}
R. John, Abraham Wald's equilibrium existence proof reconsidered,
\emph{Econom. Theory} \textbf{13} (1999), 417--428.

\bibitem{Kulpa}
W. Kulpa, The Poincar\'e--Miranda theorem,
\emph{Amer. Math. Monthly} \textbf{104} (1997), 545--550.
\href{https://doi.org/10.1080/00029890.1997.11990676}{doi:10.1080/00029890.1997.11990676}.

\bibitem{Mawhin}
J. Mawhin, Simple proofs of the Hadamard and Poincar\'e--Miranda
theorems using the Brouwer fixed point theorem,
\emph{Amer. Math. Monthly} \textbf{126} (2019), 260--263.
\href{https://doi.org/10.1080/00029890.2019.1551023}{doi:10.1080/00029890.2019.1551023}.

\bibitem{Miranda}
C. Miranda, Un'osservazione su un teorema di Brouwer,
\emph{Bollettino dell'Unione Matematica Italiana}, series~2,
\textbf{3} (1940), 5--7.
\par


\bibitem{OR}
M. J. Osborne and A. Rubinstein, \emph{Models in Microeconomic Theory},
Open Book Publishers, 2023.
\par


\bibitem{Wald34}
A. Wald, \"Uber die Produktionsgleichungen der \"okonomischen Wertlehre,
\emph{Ergebnisse eines mathematischen Kolloquiums} \textbf{7} (1936), 1--6.
\par




\end{thebibliography}
\end{document}